\documentclass[a4paper, final, notitlepage, 10pt]{article}
\usepackage{latexsym,bm}
\usepackage{amsthm}
\usepackage{amsfonts}
\usepackage{amsmath}
\usepackage[all]{xy}
\usepackage[final]{graphics}
\usepackage{fancyhdr}
\usepackage{verbatim}
\usepackage{geometry}
\usepackage{xcolor}
\usepackage[shortlabels]{enumitem}
\usepackage{tikz-cd}
\usepackage{amssymb}
\usepackage[hidelinks]{hyperref}
\usepackage[flushleft]{threeparttable}

\newtheorem{thm}{Theorem}[section]

\newtheorem{lem}[thm]{Lemma}
\newtheorem{prop}[thm]{Proposition}
\theoremstyle{definition}

\newtheorem{ques*}[thm]{Question}
\newtheorem*{theorem*}{Question}

\numberwithin{equation}{section}

\newcommand{\lemref}[1]{Lemma~\ref{#1}}

\newcommand{\CC}{\mathbb{C}}

\newcommand{\PP}{\mathbb{P}}

\newcommand{\mL}{\mathcal{L}}

\newcommand{\mO}{\mathcal{O}}

\newcommand{\wh}{\widehat}

\newcommand{\Pic}{\mathrm{Pic}}

\newcommand{\cO}{\mathcal O}

\hypersetup{pdftitle={Smooth minimal surfaces of general type with pg=0, K2=7 and involutions, II: Exclusion of two cases},
 pdfauthor={Xiang Chen, Yifan Chen, YongJoo Shin and Han Zhang}}
\title{Smooth minimal surfaces of general type with $p_g=0$,\\
       $K^2=7$ and involutions, II: Exclusion of two cases}
\author{Xiang Chen, Yifan Chen, YongJoo Shin and Han Zhang}
\date{}

\begin{document}

\begingroup
\renewcommand{\thefootnote}{}
\endgroup

\maketitle

\begin{abstract}
We prove that cases \textup{(6)(c)} and \textup{(7)(b)} in the list
of Chen--Shin--Zhang for involutions on smooth minimal surfaces of general
type with $p_g=0$ and $K^2=7$ do not occur.
\end{abstract}

\section{Introduction}

Let $S$ be a smooth minimal complex surface of general type with
$p_g(S)=0$ and $K_S^2=7$, and let $\sigma$ be an involution on $S$.
We keep the notation of \cite{CSZ26}. Denote by $R$ the divisorial part
of the fixed locus of $\sigma$ and by $k$ the number of its isolated
fixed points. Write $\Sigma=S/\langle\sigma\rangle$ and let
$\pi\colon S\to\Sigma$ be the quotient map. Blowing up the $k$ isolated
fixed points gives the commutative diagram
\[
\xymatrix{
 V\ar[r]^{\epsilon}\ar[d]_{\widetilde\pi} & S\ar[d]^{\pi}\\
 W\ar[r]_{\eta} & \Sigma ,
}
\]
where $\eta\colon W\to\Sigma$ is the minimal resolution and
$\widetilde\pi$ is the morphism induced by $\pi$. Put
$B=\pi(R)$ and $B_0=\eta^*B$. Let $N_0,\ldots,N_{k-1}$ be the
disjoint nodal curves on $W$ over the isolated fixed points.
The flat double cover $\widetilde\pi\colon V\to W$ is branched
along $B_0+\sum_{i=0}^{k-1}N_i$. Its covering data are given by a
divisor $L$ on $W$ such that
\begin{equation}\label{eq:double-cover-data}
 2L\equiv B_0+\sum_{i=0}^{k-1}N_i,\qquad
 \widetilde\pi_*\mO_V\cong\mO_W\oplus\mO_W(-L).
\end{equation}
Here $\equiv$ denotes linear equivalence.

Lee and Shin studied involutions on surfaces with $p_g=q=0$ and $K^2=7$
and described the possible quotient surfaces and branch divisors for
non-bicanonical involutions~\cite{LeeShin2014}. Chen, Shin and Zhang
refined the possibilities for $k=9$, determined those for $k=11$,
and summarized them in \cite[Table~1]{CSZ26}. They asked in
\cite[Section~4]{CSZ26} which of the cases without known examples
actually occur.
We prove the following theorem.

\begin{thm}\label{thm:main}
Cases \textup{(6)(c)} and \textup{(7)(b)} in Table~1
of Chen--Shin--Zhang~\cite{CSZ26} do not occur.
\end{thm}

We prove the exclusion of case~\textup{(6)(c)} in Section~\ref{sec:6c}:
its two possible fibre configurations are ruled out in
Subsections~\ref{subsec:6c-i} and~\ref{subsec:6c-ii}, respectively.
Case~\textup{(7)(b)} is treated in Section~\ref{sec:case7b}, where
configuration~\textup{(ii)} is excluded in Subsection~\ref{subsec:7b-ii}
and configuration~\textup{(i)} in Subsection~\ref{sec:pencil}.

In both cases $W$ is rational and $B_0=\Gamma_0+\Gamma_1$, where
$\Gamma_0$ and $\Gamma_1$ are disjoint smooth curves,
$g(\Gamma_1)=2$ and $\Gamma_1^2=0$. In case~\textup{(6)(c)} one
has $k=9$, $K_W^2=-2$ and $(g(\Gamma_0),\Gamma_0^2)=(2,-2)$.
In case~\textup{(7)(b)} one has $k=11$, $K_W^2=-4$ and
$(g(\Gamma_0),\Gamma_0^2)=(3,-2)$.

\section{The case \texorpdfstring{$k=9$}{k=9}: exclusion of case \textup{(6)(c)}}\label{sec:6c}
In this section we show that case~\textup{(6)(c)} cannot occur.
The proof proceeds by excluding the two possible configurations of the
rational fibration on $W$.

Suppose that $\sigma$ realizes case~\textup{(6)(c)} of \cite[Table~1]{CSZ26}.
Recall that $W$ is a smooth rational surface with nine pairwise disjoint
$(-2)$-curves $N_0,\ldots,N_8$ and $K_W^2=-2$.
By \cite[Theorem~1.1 and Propositions~2.7 and 2.8~(3)]{CSZ26},
there is a rational fibration $f \colon W\rightarrow \PP^1$ and
a $(-1)$-curve $G$ with $G\cdot{}N_0=1$ and $G\cdot{}B_0=5$, disjoint from
$N_1,\ldots,N_8$, with the following properties:
\begin{enumerate}[\upshape (1)]
\item The fibration $f$ contains the following four singular fibres:
         \begin{align}
         F_j:=N_{2j-1}+2G_j+N_{2j}, \quad j=1, 2, 3, 4, \label{eq:fibres}
         \end{align}
         where for $j=1, 2, 3, 4$, $G_j$ is a reduced curve with $G_j^2=-1$, $G_j\cdot{}N_{2j-1}=G_{j}\cdot{}N_{2j}=1$ and $G_j\cdot{}B_0=6$, and for $j=2, 3, 4$,
         $G_j$ is a $(-1)$-curve.
\item There are two possibilities for the reduced curve $G_1$:
    \begin{enumerate}
     \item[(i)]$G_1=G+N_0+Z$, where $Z$ is a $(-2)$-curve with $Z\cdot{}G=0$, $Z\cdot{}N_0=Z\cdot{}N_1=Z\cdot{}N_2=1$ and $B_0\cdot{}Z=1$. In this case,
      \eqref{eq:fibres} lists all the singular fibres of $f$.

      \item[(ii)]  $G_1$ is a $(-1)$-curve. In this case, besides \eqref{eq:fibres}, $f$ contains another singular fibre
      $F_0:=G+N_0+Z$, where $Z$ is a $(-1)$-curve with  $Z\cdot{}G=0$, $Z\cdot{}N_0=1$ and $B_0\cdot{}Z=7$.
   \end{enumerate}
\item Denote by $F$ a general fibre of $f$. Then $B_0=\Gamma_0+\Gamma_1$,
where $\Gamma_0$ and $\Gamma_1$ are disjoint smooth curves of genus two,
both disjoint from $N_0,\ldots,N_8$, and
\begin{equation}\label{eq:classes}
 \Gamma_0\equiv -4K_W+F+2G+N_0,\qquad
 \Gamma_1\equiv -2K_W+F,\qquad
 \Gamma_0^2=-2,\quad\Gamma_1^2=0 .
\end{equation}
In particular, $F\cdot{}\Gamma_0=8$ and $F\cdot{}\Gamma_1=4$.
\end{enumerate}
For $j=1,\ldots,4$, let $t_j\in\PP^1$ be the point with
$f^*(t_j)=F_j$. In case~(ii), let $t_0\in\PP^1$ be the point with
$f^*(t_0)=F_0$.

\subsection{\texorpdfstring{A double cover of $W$}{A double cover of W}}
Following the method of \cite{manynodes}, 
we construct a double cover of $W$ branched along $N_1+\cdots+N_8$.

Summing the four fibre relations \eqref{eq:fibres}, we obtain
\begin{equation}\label{eq:case6ccoveringdata}
 \widehat{\mL}^{\otimes 2}\cong\mO_W(N_1+\cdots+N_8),
 \qquad
 \widehat{\mL}=\mO_W(2F-G_1-G_2-G_3-G_4).
\end{equation}

\begin{lem}\label{eq:restritionLhat}
We have $\widehat{\mL}|_{\Gamma_1}\cong\mO_{\Gamma_1}$.
\end{lem}
\begin{proof}
Put $\gamma=f|_{\Gamma_1}$. Since $\Gamma_1$ is disjoint from the
$N_j$, the fibres of $\gamma$ over $t_1,\ldots,t_4$ are even:
$\gamma^*(t_j)=2G_j|_{\Gamma_1}$.
By adjunction and \eqref{eq:classes},
\[
 \mO_{\Gamma_1}(\Gamma_1)
 \cong \omega_{\Gamma_1}^{\otimes 2}\otimes\mO_{\Gamma_1}(-F)\cong\omega_{\Gamma_1}^{\otimes 2}\otimes \gamma^*\mO_{\PP^1}(-1).
\]
Suppose $\mO_{\Gamma_1}(\Gamma_1)\cong \mO_{\Gamma_1}$. 
Then the exact sequence 
$$0 \rightarrow \mO_W \rightarrow \mO_W(\Gamma_1) \rightarrow \mO_{\Gamma_1}(\Gamma_1)\rightarrow 0$$
and $H^1(W,\mO_W)=0$ give
$h^0(W,\mO_W(\Gamma_1))=2$.
Since $\Gamma_1$ is irreducible and $\Gamma_1^2=0$, 
$|\Gamma_1|$ has no base points. As $\Gamma_0\cdot{}\Gamma_1=0$,
$\Gamma_0$ is contained in a fibre of this pencil, contradicting
$F\cdot{}\Gamma_0=8>4=F\cdot{}\Gamma_1$ and the nefness of $F$.

Thus $\gamma^*\mO_{\PP^1}(1)\not\cong\omega_{\Gamma_1}^{\otimes 2}$.
By \lemref{lem:genus2degree4}, $\gamma$ does not factor through the hyperelliptic morphism of $\Gamma_1$ and 
the sum of the four half-fibres is
linearly equivalent to $2F|_{\Gamma_1}$. Now
\eqref{eq:case6ccoveringdata} gives the assertion.
\end{proof}

Let $\alpha\colon\widehat W\to W$ be the double cover branched along
$N_1+\cdots+N_8$, defined by \eqref{eq:case6ccoveringdata}.
The cover is smooth and connected. The following pullbacks apply
in both configurations (i) and (ii):
\begin{itemize}
 \item For $j=1,\ldots,8$, $\alpha^*N_j=2\wh{N}_j$, where
 $\wh{N}_j$ is a $(-1)$-curve mapped isomorphically onto $N_j$.
 \item By \lemref{eq:restritionLhat},
 \[\alpha^*\Gamma_1=\wh{\Gamma}_{1,+}+\wh{\Gamma}_{1,-}.\]
 The curves $\wh{\Gamma}_{1,+}$ and $\wh{\Gamma}_{1,-}$ are disjoint, each is isomorphic to $\Gamma_1$,
 and $\wh{\Gamma}_{1,\pm}^2=0$.
 \item The restriction of $\alpha$ over $\Gamma_0$ is \'etale.
 Thus $\alpha^*\Gamma_0$ is either a smooth genus-three curve with self-intersection number $-4$,
 or the sum of two disjoint curves isomorphic to
 $\Gamma_0$, each with self-intersection number $-2$.
 \item The pullback of a general fibre $F$ of $f$ is the sum of two
 disjoint smooth rational curves. 
 \item For $j=2,3,4$, $\alpha^*G_j=\wh{G}_j$ is a smooth rational
 curve of square $-2$. The map $\alpha|_{\wh{G}_j}\colon \wh{G}_j \rightarrow G_j$ is a double cover branched at the two points $G_j\cap N_{2j-1}$ and $G_j\cap N_{2j}$. Hence
 \[
  \alpha^*F_j=2(\wh{N}_{2j-1}+\wh{G}_j+\wh{N}_{2j}).
 \]
\end{itemize}
We leave the remaining components of the fibres in configurations (i) and (ii) to the respective subsections below.

\subsection{Exclusion of configuration (i)}\label{subsec:6c-i}
In this case $G_1=G+N_0+Z$. We first describe the inverse images
of these three curves under $\alpha$.
\begin{itemize}
 \item $\alpha^*G=\wh{G}_++\wh{G}_-$. The curves $\wh{G}_+$ and $\wh{G}_-$ are disjoint
 $(-1)$-curves, each mapped isomorphically onto $G$, since $G$
 is disjoint from the branch divisor.
 \item $\alpha^*N_0=\wh{N}_{0,+}+\wh{N}_{0,-}$. Similarly, these
 are disjoint $(-2)$-curves, each mapped isomorphically onto $N_0$.
 We choose the signs so that $\wh{G}_\pm$ meets $\wh{N}_{0,\pm}$
 once and is disjoint from $\wh{N}_{0,\mp}$.
 \item $\alpha^*Z=\wh{Z}$ is a smooth rational curve with
 $\wh{Z}^2=-4$. The map $\alpha|_{\wh{Z}}\colon \wh{Z}\to Z$ is the double cover branched
 at $Z\cap N_1$ and $Z\cap N_2$. The curve $\wh{Z}$ meets transversely each
 of $\wh{N}_1,\wh{N}_2,\wh{N}_{0,+},\wh{N}_{0,-}$ at one point.
\end{itemize}
In particular, the pullback of $F_1=N_1+2(G+N_0+Z)+N_2$ is
\[
 \alpha^*F_1=2(\wh{N}_1+\wh{N}_2+\wh{G}_++\wh{G}_-
               +\wh{N}_{0,+}+\wh{N}_{0,-}+\wh{Z}).
\]

By \eqref{eq:classes} and $F\equiv F_1$, we have
\[
 2\Gamma_1\equiv -4K_W+2F
 \equiv \Gamma_0+2Z+N_0+N_1+N_2.
\]
Set $H_1=2\Gamma_1$ and $H_0=\Gamma_0+2Z+N_0+N_1+N_2$.
The two divisors are disjoint: they have no common component and
$H_0\cdot{}H_1=0$. They therefore span a base point free pencil defining
$h\colon W\to\PP^1$. Let $u_k=h(H_k)$ for $k=0,1$.

The divisor $\alpha^*H_1=2\wh{\Gamma}_{1,+}+2\wh{\Gamma}_{1,-}$
has two connected components. Hence the Stein factorization
of $h\circ\alpha$ has a finite map $\xi: C \rightarrow \PP^1$ of degree two.
We have the diagram
\begin{align}
\xymatrix{
\wh{W} \ar"2,1"_{\wh{h}} \ar"1,2"^{\alpha} & W \ar"2,2"^h\\
C \ar"2,2"^{\xi} & \PP^1
}
\label{diag:stein-h-alpha}
\end{align}
On the other hand,
\[
 \alpha^*H_0=\alpha^*\Gamma_0+2\wh{Z}+\wh{N}_{0,+}+\wh{N}_{0,-}
                 +2\wh{N}_1+2\wh{N}_2.
\]
Every component of $\alpha^*\Gamma_0$ meets $\wh{Z}$, because it
maps onto $\Gamma_0$ and $\Gamma_0\cdot{}Z=1$. Together with the
intersections listed above, this shows that $\alpha^*H_0$ has
connected support. Thus there is just one point $c_0$ over $u_0$
under $\xi$, and $\xi^*(u_0)=2c_0$. It follows that
\[
 \alpha^*H_0=\wh{h}^{\,*}\xi^*(u_0)=2\wh{h}^{\,*}(c_0).
\]
This contradicts the fact that $\wh{N}_{0,+}$ has multiplicity one
in $\alpha^*H_0$.

This excludes case~(i).

\subsection{Exclusion of configuration (ii)}\label{subsec:6c-ii}

In this case $G$, $N_0$ and $Z$ are disjoint from the branch divisor
$N_1+\cdots+N_8$. Their inverse images under $\alpha$ are as follows:
\begin{itemize}
 \item $\alpha^*G=\wh{G}_++\wh{G}_-$, where the two curves are
 disjoint $(-1)$-curves, each mapped isomorphically onto $G$.
 \item $\alpha^*N_0=\wh{N}_{0,+}+\wh{N}_{0,-}$, where the two curves
 are disjoint $(-2)$-curves, each mapped isomorphically onto $N_0$.
 \item $\alpha^*Z=\wh{Z}_++\wh{Z}_-$, where the two curves are
 disjoint $(-1)$-curves, each mapped isomorphically onto $Z$.
\end{itemize}
The signs may be chosen so that $\wh{G}_\pm$ and $\wh{Z}_\pm$
each meet $\wh{N}_{0,\pm}$ once. The two chains are disjoint,
and $\wh{G}_\pm\cdot{}\wh{Z}_\pm=0$.

Since $F$ is disjoint from $N_1+\cdots+N_8$, $\alpha^*F$ splits into
two smooth rational curves. The Stein factorization of $f\circ\alpha$
gives a ruling $\wh f\colon\wh W\to E$.
Let $\rho\colon\wh W\to Y$ be the contraction of
$\wh N_1,\ldots,\wh N_8$. The ruling $\wh f$ induces a ruling
$g\colon Y\to E$, giving the following diagram:
\begin{align}
\xymatrix{
Y \ar"2,1"_g & \wh{W} \ar"1,1"_{\rho} \ar"1,3"^{\alpha}
                         \ar"2,2"_{\wh f} & W \ar"2,3"^f\\
E \ar@{=}"2,2" & E \ar"2,3"^{\beta} & \PP^1
}
\label{diag:stein-f-alpha}
\end{align}
where $E$ is an elliptic curve and $\beta \colon E \rightarrow \PP^1$ is the double cover of $\PP^1$ branched along the four points $t_1, \ldots, t_4$. For $j=1,\ldots,4$, let $b_j$ be the point of $E$ over $t_j$.

Over each $b_j$, $\rho$ contracts the $(-1)$-curves $\wh{N}_{2j-1}$ and $\wh{N}_{2j}$ in 
$\wh{f}^*(b_j)=\wh{N}_{2j-1}+\wh{G}_j+\wh{N}_{2j}$ and thus $g^*(b_j)$ is a smooth fibre. Thus the only singular fibres of $g$ are
\[
 G_++N_{0,+}+Z_+,\qquad G_-+N_{0,-}+Z_-,
\]
each a reduced chain of curves with self-intersections $-1,-2,-1$.
Here we denote the images of the curves 
$\wh{G}_\pm$, $\wh{N}_{0,\pm}$ and $\wh{Z}_\pm$ on $\wh W$ under $\rho$ by removing their hats.

The curves $\Gamma_{1,+}$ and $\Gamma_{1,-}$ are disjoint bisections
of square zero. Let $F_g$ be a general fibre of $g$. Then
$(F_g+\Gamma_{1,+})^2=4>0$,
$(F_g+\Gamma_{1,+})\cdot(\Gamma_{1,+}-\Gamma_{1,-})=0$,
and $(\Gamma_{1,+}-\Gamma_{1,-})^2=0$.
By the Hodge index theorem, $\Gamma_{1,+}$ and $\Gamma_{1,-}$
are numerically equivalent. Since $\Gamma_1\cdot{}Z=2$, it follows that
\[
 \Gamma_{1,+}\cdot{}Z_\pm=\Gamma_{1,-}\cdot{}Z_\pm=1.
\]
It follows that $\mO_Y(\Gamma_{1,+}-\Gamma_{1,-})\in\Pic^0(Y)=g^*\Pic^0(E)$. Thus
\[
 \mO_Y(\Gamma_{1,+}-\Gamma_{1,-})\cong g^*P,
 \qquad P\in\Pic^0(E).
\]

Let $H=\rho_*(\alpha^*\Gamma_0)$. We distinguish two cases.

\begin{enumerate}[\upshape (1)]
\item Suppose that $H$ is irreducible. Then $H\to\Gamma_0$ is an
\'etale double cover, so $H$ is a smooth curve of genus three.
By the projection formula and \eqref{eq:classes},
\[
 \deg(g|_H)=8,\qquad H\cdot{}(Z_++Z_-)=10.
\]
Since $H$ is disjoint from $\Gamma_{1,+}$ and $\Gamma_{1,-}$,
restricting $\mO_Y(\Gamma_{1,+}-\Gamma_{1,-})\cong g^*P$ to $H$
gives $(g|_H)^*P\cong\mO_H$. Taking norms $N_{g|_H}$ gives
$P^{\otimes 8}\cong\mO_E$. Let $n$ be the order of $P$.
Then $g|_H$ lifts to the cyclic \'etale cover $E'\to E$ of degree
$n$ defined by $P$. Since $E'$ is elliptic and $H$ has genus three,
the induced map $H\to E'$ has degree at least two. 
Thus $2n\le \deg(g|_H)=8$.

The disjoint divisors $n\Gamma_{1,+}\equiv n\Gamma_{1,-}$ span a
base point free pencil. Since $\Gamma_{1,+}\cdot{}H=0$, some member
$D$ of the pencil contains $H$. Neither $Z_+$ nor $Z_-$ is contained in a member
of the pencil, since $\Gamma_{1,+}\cdot{}Z_\pm=1$. Hence
\[
 10=H\cdot{}(Z_++Z_-)
 \le D\cdot{}(Z_++Z_-)=2n\le8,
\]
a contradiction.

\item Suppose that $H=H_++H_-$, where $H_+$ and $H_-$ are disjoint
and each maps isomorphically onto $\Gamma_0$. Then $H_+$ has genus
two, and the projection formula gives
\[
 \deg(g|_{H_+})=4,\qquad H_+\cdot{}(Z_++Z_-)=5.
\]
Restricting $\mO_Y(\Gamma_{1,+}-\Gamma_{1,-})\cong g^*P$ to $H_+$
and taking norms now gives $P^{\otimes 4}\cong\mO_E$. Let $n$ be
the order of $P$. As in~(1), $g|_{H_+}$ lifts to the cyclic
\'etale cover $E'\to E$ of degree $n$. Since $H_+$ has genus two,
the induced map $H_+\to E'$ has degree at least two. 
Thus $2n\le \deg(g|_{H_+})=4$.

As $\Gamma_{1,+}\cdot{}H_+=0$, a member $D$ of the pencil spanned
by $n\Gamma_{1,+}$ and $n\Gamma_{1,-}$ contains $H_+$. Again
$Z_+$ and $Z_-$ are horizontal for this pencil, so
\[
 5=H_+\cdot{}(Z_++Z_-)
 \le D\cdot{}(Z_++Z_-)=2n\le4,
\]
a contradiction.
\end{enumerate}
Together with the exclusion of configuration~(i), this proves that
case~\textup{(6)(c)} does not occur.

\section{The case \texorpdfstring{$k=11$}{k=11}: exclusion of case \textup{(7)(b)}}\label{sec:case7b}
In this section we show that case~\textup{(7)(b)} cannot occur.
The two possible fibre configurations are excluded in turn: the adjoint
system rules out configuration~\textup{(ii)}, while the genus-four pencil
and its generic Jacobian rule out configuration~\textup{(i)}.

Suppose that Case~\textup{(7)(b)} occurs. Let $W$ be the minimal resolution of
the quotient by the bicanonical involution and let $N_0,\ldots,N_{10}$
be its eleven disjoint nodal curves. By \cite[Lemma~3.2 and
Propositions~3.4, 3.6(2)]{CSZ26}, $W$ is rational, $K_W^2=-4$ and
$\rho(W)=14$. There is a rational fibration $f:W\to\PP^1_{\CC}$
with general fibre $F$ and a $(-1)$-curve $G$ such that the remaining
branch divisor $B_0$ satisfies
\begin{gather}
 B_0=\Gamma_0+\Gamma_1,\qquad
 (g(\Gamma_0),\Gamma_0^2)=(3,-2),\quad
 (g(\Gamma_1),\Gamma_1^2)=(2,0),\label{eq:data}\\
 \Gamma_0\equiv-3K_W+2F+2G+N_0,\qquad
 \Gamma_1\equiv-K_W+F.\label{eq:7b-classes}
\end{gather}
The curves $\Gamma_0,\Gamma_1$ are smooth, disjoint from one another
and from the $N_i$. Moreover,
\[
 G\cdot N_0=1,\qquad G\cdot N_i=0\ (i\ge1),\qquad
 G\cdot \Gamma_0=2,\qquad G\cdot \Gamma_1=1.
\]
Five singular fibres of $f$ have the form
\begin{equation}\label{eq:fivefibres}
 F_j=N_{2j-1}+2G_j+N_{2j},\qquad 1\le j\le5 .
\end{equation}
By \cite[Proposition~3.4(5)]{CSZ26}, there are two possibilities.
\begin{enumerate}[label=\textup{(\roman*)},leftmargin=2em]
\item $G_1=G+N_0+Z$, where $Z^2=-2$, $Z\cdot G=0$ and
$Z\cdot N_0=Z\cdot N_1=Z\cdot N_2=1$. The other $G_j$ are $(-1)$-curves.
The five fibres in \eqref{eq:fivefibres} are all the singular fibres.
\item All $G_j$ are $(-1)$-curves. There is one further singular
fibre $G+N_0+Z$, where $Z^2=-1$, $Z\cdot G=0$ and $Z\cdot N_0=1$.
\end{enumerate}
Intersections between distinct components not prescribed by these
fibre configurations are zero. Intersecting \eqref{eq:7b-classes} with
$Z$ gives $(Z\cdot \Gamma_0,Z\cdot \Gamma_1)=(1,0)$ in \textup{(i)} and $(4,1)$
in \textup{(ii)}.

We first determine the normal bundle of $\Gamma_1$ in the two configurations.

\begin{lem}\label{lem:normal}
Put $\mathcal N=\cO_{\Gamma_1}(\Gamma_1)$ and $p=G\cap\Gamma_1$.
Then $f|_{\Gamma_1}$ is the hyperelliptic map and
\begin{equation}\label{eq:normal}
 \mathcal N\ne\cO_{\Gamma_1},\qquad
 3\mathcal N=K_{\Gamma_1}-2p.
\end{equation}
In both alternatives,
\[
h^0(W,\Gamma_1)=1.
\]
In (i), $p$ is Weierstrass and $\mathcal N$ has exact order three.
In (ii), if
$q=Z\cap\Gamma_1$, then $p,q$ are distinct hyperelliptic conjugates
and $3\mathcal N=q-p$.
\end{lem}
\begin{proof}
By \eqref{eq:7b-classes} and adjunction, $F|_{\Gamma_1}\equiv K_{\Gamma_1}$.
Thus $f|_{\Gamma_1}$ is the hyperelliptic map. Substituting
$K_W\equiv F-\Gamma_1$ in the class of $\Gamma_0$ gives
$\Gamma_0\equiv3\Gamma_1-F+2G+N_0$. Since $\Gamma_0$ and $N_0$ are disjoint from $\Gamma_1$, restriction to
$\Gamma_1$ gives the relation in $\Pic(\Gamma_1)$
\[
 3\mathcal N=K_{\Gamma_1}-2p .
\]

Since $q(W)=0$, the divisor sequence for $\Gamma_1$ gives
$h^0(W,\Gamma_1)=1+h^0(\Gamma_1,\mathcal N)$.
If $\mathcal N$ were trivial, $|\Gamma_1|$ would be a pencil.
A member distinct from $\Gamma_1$ has intersection zero with it,
so the pencil would be base-point-free. It would contract $\Gamma_0$,
since $\Gamma_0\cdot \Gamma_1=0$. A member containing $\Gamma_0$ would then
satisfy, by nefness of $F$,
\[
 2=F\cdot \Gamma_1\ge F\cdot \Gamma_0=6 .
\] This proves
$\mathcal N\ne\cO_{\Gamma_1}$ and hence $h^0(W,\Gamma_1)=1$.

In \textup{(i)}, $F_1|_{\Gamma_1}=2p$, so $2p\equiv K_{\Gamma_1}$.
Thus $p$ is Weierstrass and $\mathcal N$ has order three.
In \textup{(ii)}, $(G+N_0+Z)|_{\Gamma_1}=p+q$. Since $G\cdot Z=0$ the
points are distinct, and $p+q\equiv K_{\Gamma_1}$ makes them
hyperelliptic conjugates. It follows that $3\mathcal N=q-p$.
\end{proof}

\subsection{The adjoint system: exclusion of (ii)}\label{subsec:7b-ii}
\label{sec:adjoint}

\begin{prop}\label{prop:adjoint}
In either configuration, $\Theta=\cO_{\Gamma_0}(G)$ is an odd theta characteristic:
$\Theta^{\otimes 2}\cong\omega_{\Gamma_0}$ and $h^0(\Gamma_0,\Theta)=1$.
\end{prop}

\begin{proof}
By \eqref{eq:7b-classes},
\[
 K_W+\Gamma_0\equiv 2\Gamma_1+2G+N_0 .
\]
The restriction of the displayed equivalence to $\Gamma_0$ gives $\omega_{\Gamma_0}\cong\Theta^{\otimes 2}$.
The scheme-theoretic intersection $\Gamma_0\cap G$, viewed as a divisor on $\Gamma_0$, represents $\Theta$.

Restricting first to $G$ or to $\Gamma_0$, and then to $\Gamma_0\cap G$, gives the
commutative diagram
\[
\begin{tikzcd}[column sep=1em,row sep=large,cells={font=\small}]
0 \arrow[r] &
H^0(W,K_W+\Gamma_0-G) \arrow[r] \arrow[d,"r_0"'] &
H^0(W,K_W+\Gamma_0) \arrow[r,"r_G"] \arrow[d,"r_{\Gamma_0}"] &
H^0(G,\cO_G(K_W+\Gamma_0)) \arrow[d,"e_G"] \arrow[r] & 0 \\
0 \arrow[r] &
H^0(\Gamma_0,\omega_{\Gamma_0}(-(\Gamma_0\cap G))) \arrow[r] &
H^0(\Gamma_0,\omega_{\Gamma_0}) \arrow[r,"e_{\Gamma_0}"] &
H^0(\Gamma_0\cap G,\cO_{\Gamma_0\cap G}(K_W+\Gamma_0)) \arrow[r] & 0 .
\end{tikzcd}
\]
Since $G|_{\Gamma_0}=\Gamma_0\cap G$, the rows are induced by the divisor sequences for
$G\subset W$ and $\Gamma_0\cap G\subset \Gamma_0$. To establish exactness on the right,
first note that $p_g(W)=q(W)=0$. The adjunction sequence for $\Gamma_0$ gives
\begin{equation}\label{eq:adjunctionsections}
 H^0(W,K_W+\Gamma_0)\cong H^0(\Gamma_0,\omega_{\Gamma_0}),\qquad h^0(W,K_W+\Gamma_0)=3 .
\end{equation}
On $G\cong\PP^1$ we have $(K_W+\Gamma_0)\cdot G=2-2+1=1$ and $\deg(\Gamma_0\cap G)=2$.
The kernel sheaf of $e_G$ is therefore $\cO_{\PP^1}(-1)$, so $e_G$
is an isomorphism also when $\Gamma_0\cap G$ is nonreduced.

It remains to compute $\ker r_G$. Since $(K_W+\Gamma_0-G)\cdot N_0=-1$, the
curve $N_0$ is fixed in $|K_W+\Gamma_0-G|$. Removing it leaves
$|2\Gamma_1+G|$. For $m=1,2$ the restriction sequence is
\[
 0\longrightarrow\cO_W((m-1)\Gamma_1+G)
 \longrightarrow\cO_W(m\Gamma_1+G)
 \longrightarrow\cO_{\Gamma_1}(m\mathcal N+p)\longrightarrow0 .
\]
By Lemmas~\ref{lem:normal} and~\ref{lem:vanishing} the last term has
no sections for either value of $m$. Thus
\[
 \dim\ker r_G=h^0(W,2\Gamma_1+G)=h^0(W,G)=1,
\]
where the last equality follows from $G^2=-1$. It follows from
\eqref{eq:adjunctionsections} that $r_G$ has rank two, so it is
surjective. The right square now gives the surjectivity of $e_{\Gamma_0}$,
and the vertical isomorphisms identify the two kernels. As
$\omega_{\Gamma_0}(-(\Gamma_0\cap G))\cong\Theta$, we obtain $h^0(\Gamma_0,\Theta)=1$.
\end{proof}

\begin{proof}[Proof of the exclusion of (ii)]
Let $\gamma=f|_{\Gamma_0}:\Gamma_0\to\PP^1_{\CC}$. This map has
degree six. By the Riemann--Hurwitz formula,
$\deg R_\gamma=2\cdot3-2+12=16$.
Each $F_j$ restricts to twice an effective divisor of degree three on
$\Gamma_0$. The possible multiplicities and their contributions to
$R_\gamma$ are
\[
 \begin{array}{c|ccc}
 \text{fibre type}&(2,2,2)&(4,2)&(6)\\ \hline
 \text{ramification degree}&3&4&5 .
 \end{array}
\]
The five fibres contribute at least $15$. Hence either all five have
type $(2,2,2)$ and there is one further simple branch value, or four
have type $(2,2,2)$ and the fifth has type $(4,2)$.

By Lemma~\ref{lem:genusthree}, $\gamma$ factors through the
hyperelliptic map of $\Gamma_0$. By the same lemma and
Proposition~\ref{prop:adjoint}, the unique effective divisor in
$|\Theta|$ is the sum of two distinct Weierstrass points. This divisor
is $\Gamma_0\cap G$. Both points therefore ramify for $\gamma$, and
both lie over the value of the additional fibre $G+N_0+Z$.
Their contribution, together with that of the five fibres, gives
\[
 16=\deg R_\gamma\ge 5\cdot3+2=17 ,
\]
a contradiction.
\end{proof}

\subsection{The genus-four pencil: exclusion of (i)}\label{sec:pencil}
Throughout this subsection we assume configuration \textup{(i)} and write
\[
 H_0=\Gamma_0+N_0+2Z+N_1+N_2.
\]
\begin{lem}\label{lem:pencil}
The complete system $|3\Gamma_1|$ defines a genus-four fibration
$\varphi\colon W\to\PP^1$ with fibres $3\Gamma_1$ and $H_0$.
Its only multiple fibre is $3\Gamma_1$.
\end{lem}
\begin{proof}
By \eqref{eq:fivefibres} in configuration \textup{(i)},
$F_1=2G+2N_0+2Z+N_1+N_2$. Hence \eqref{eq:7b-classes} gives
\[
 H_0\equiv\Gamma_0+F-2G-N_0\equiv3\Gamma_1 .
\]
The divisors $H_0$ and $3\Gamma_1$ have disjoint supports, so they
generate a base-point-free pencil. To see that the pencil is complete,
restrict $m\Gamma_1$ to $\Gamma_1$ for $m=1,2,3$. The restriction is
$m\mathcal N$, and $\mathcal N$ has order three by Lemma~\ref{lem:normal}.
The divisor sequences give
\[
 h^0(W,\Gamma_1)=h^0(W,2\Gamma_1)=1,\qquad h^0(W,3\Gamma_1)\le2 .
\]
Thus $h^0(W,3\Gamma_1)=2$. In the Stein factorization of this pencil
the intermediate curve is rational since $q(W)=0$. If its map to
$\PP^1$ had degree $e>1$, pulling back $H^0(\PP^1,\cO_{\PP^1}(e))$
from the intermediate curve would give $h^0(W,3\Gamma_1)\ge e+1$.
Hence the fibres are connected. A smooth general fibre $H$ has
$H^2=0$, $K_W\cdot H=3K_W\cdot \Gamma_1=6$, and genus four by adjunction.

The multiplicity of any multiple fibre divides $H\cdot G=3$. If $3E$ were
another triple fibre, $3E\equiv3\Gamma_1$ would give $E\equiv\Gamma_1$
since $\Pic(W)$ is torsion-free. This contradicts $h^0(W,\Gamma_1)=1$.
\end{proof}

\subsubsection*{Restriction to a generic fibre and specialization at an odd multiple fibre}

Let $h:T\to\mathbb P^1_{\mathbb C}$ be a fibration
from a smooth projective surface with smooth
geometrically connected generic fibre $X$ over
the function field $K=\mathbb C(s)$ of the base.
Denote by $J_X=\Pic^0_{X/K}$ its Jacobian, by $H$ the divisor class of a scheme-theoretic
fibre of $h$, and by $V_h\subset\Pic(T)$ the subgroup
generated by the irreducible components of the fibres. Put
$H^\perp=\{D\in\Pic(T):D\cdot H=0\}$.

\begin{lem}\label{lem:mw-restrict}
Restriction to $X$ induces
\[
 H^\perp/V_h
 \ \cong\ \ker(\deg:\Pic(X)\to\mathbb Z)
 \ \lhook\joinrel\longrightarrow\ J_X(K).
\]
\end{lem}

\begin{proof}
Consider the surjective restriction homomorphism
\[
r:\operatorname{Pic}(T)\longrightarrow\operatorname{Pic}(X),
\qquad [D]\longmapsto[D|_X].
\]
We have $\ker r=V_h$ and $\deg(D|_X)=D\cdot H$
for every divisor $D$ on $T$.
Then 
\[
\begin{aligned}
\relax[D]\in H^\perp
&\textrm{ iff } D\cdot H=0\\
&\textrm{ iff }\deg(D|_X)=0\\
&\textrm{ iff }
r([D])\in
\ker\bigl(\deg:\operatorname{Pic}(X)
\longrightarrow\mathbb Z\bigr).
\end{aligned}
\]
Thus
\[
H^\perp
=r^{-1}\left(
\ker\bigl(\deg:\operatorname{Pic}(X)
\longrightarrow\mathbb Z\bigr)
\right).
\]
Since $r$ is surjective, its restriction
\[
r_0:H^\perp\longrightarrow
\ker\bigl(\deg:\operatorname{Pic}(X)
\longrightarrow\mathbb Z\bigr)
\]
is also surjective. Furthermore, every vertical divisor has
intersection number zero with $H$, so that
\[
V_h\subseteq H^\perp.
\]
Hence
\[
\ker r_0=H^\perp\cap\ker r=H^\perp\cap V_h=V_h.
\]
We therefore obtain 
\[
H^\perp/V_h
\cong
\ker\bigl(\deg:\operatorname{Pic}(X)
\longrightarrow\mathbb Z\bigr).
\]

Since $X$ is a smooth geometrically connected
projective curve over $K$, the natural
homomorphism
\[
\lambda:
\ker\bigl(\deg:\operatorname{Pic}(X)
\longrightarrow\mathbb Z\bigr)
\longrightarrow J_X(K)
\]
is injective by \cite[Theorem~8.1]{MWMilneJV}.
\end{proof}

For a smooth connected projective curve $C$ over
$\mathbb C$, let $J(C):=\operatorname{Pic}^0_{C/\mathbb C}$
denote its Jacobian.
For an abelian group $A$, denote by
$
A[2]:=\{a\in A~|~2a=0\}
$
its two-torsion subgroup.
\begin{lem}\label{lem:mw-special}
Suppose $h$ is as in Lemma~\ref{lem:mw-restrict} and has a
scheme-theoretic fibre $mC$, where $C$ is smooth and connected and
$m$ is odd. Then $J_X(K)[2]$ injects into a group isomorphic to
$J(C)(\CC)[2]$. In particular $\#J_X(K)[2]\le 2^{2g(C)}$. 
\end{lem}
\begin{proof}
Let $b\in\mathbb P^1_{\mathbb C}$ be the point
such that
$
h^*(b)=mC,
$
where $C$ is smooth and connected and $m$ is odd.
Let $t_b$ be a local parameter at $b$, and put
\[
R_0
:=\widehat{\mathcal O}_{\mathbb P^1,b}
\simeq\mathbb C[[t_b]],
\qquad
K_0:=\operatorname{Frac}(R_0)
=\mathbb C((t_b)).
\]
Consider the cyclic extension
\[
R_0\hookrightarrow R_1:=\mathbb C[[u]],~ 
t_b\longmapsto u^m.
\]
Its induced extension of fraction fields is
$
K_0\hookrightarrow K_1:=\mathbb C((u))
$
such that
$
[K_1:K_0]=m.
$
In particular, we have the inclusions
$
K\hookrightarrow K_0\hookrightarrow K_1.
$

Put
$
\mathcal T_0
:=T\times_{\mathbb P^1_{\mathbb C}}
\operatorname{Spec}R_0
$
and
$
\mathcal T_1
:=\mathcal T_0\times_{\operatorname{Spec}R_0}
\operatorname{Spec}R_1.
$
Let
$
\nu:\mathcal Y\longrightarrow\mathcal T_1
$
be the normalization of $\mathcal T_1$.
Since $\mathcal O_{\mathbb P^1_{\mathbb C},b}$
is excellent, the completion morphism is regular.
Since $T$ is smooth and regular morphisms are
preserved under base change, $\mathcal T_0$ is regular.
Moreover, the scheme-theoretic special fibre
of $\mathcal T_0$ is $mC$.

\bigskip
We now describe the normalization morphism
$\nu$ locally near the special fibre.
Let $U=\operatorname{Spec}A$ be an affine open
neighbourhood of a point of $C$ in $\mathcal T_0$
such that $C\cap U$ is defined by a single
equation $z=0$.
Since the special fibre is $mC$, we have
$
t_b=z^m a
$
for some unit $a\in A^\times$.

As
$
R_1\simeq R_0[u]/(u^m-t_b),
$
the base change of $U$ to $\operatorname{Spec}R_1$
is given by
\[
\begin{aligned}
A_1
:=A\otimes_{R_0}R_1
\simeq A[u]/(u^m-t_b)
=A[u]/(u^m-z^ma).
\end{aligned}
\]
In the total ring of fractions of $A_1$, put
$
v:=\frac{u}{z}.
$
Then
$
v^m=\frac{u^m}{z^m}=a.
$
Consider the $A$-algebra
\[
\widetilde A:=A[v]/(v^m-a).
\]
There is a natural homomorphism
$A_1\to\widetilde A$ given by $u\mapsto zv$.
Since $\widetilde A$ is a free $A$-module of rank $m$
and $mv^{m-1}\in\widetilde A^\times$, the morphism
$
\operatorname{Spec}\widetilde A
\longrightarrow\operatorname{Spec}A
$
is finite \'etale of degree $m$.
In particular, $\widetilde A$ is finite over $A$
and hence finite over $A_1$.

Since $A$ is regular, $\widetilde A$ is regular
and, in particular, normal.
On the other hand, after inverting $z$, we have
\[
\begin{aligned}
A_1[z^{-1}]
=A[z^{-1}][u]/(u^m-z^ma)
\simeq A[z^{-1}][v]/(v^m-a)
=\widetilde A[z^{-1}],
\end{aligned}
\]
where the isomorphism is given by $u=zv$.
Since both $A_1$ and $\widetilde A$ are free
$A$-modules and $z$ is a non-zero-divisor in $A$,
it is a non-zero-divisor in both algebras.
Thus the homomorphism $A_1\to\widetilde A$
is injective and induces an isomorphism of
their total rings of fractions.

Thus $\widetilde A$ is finite and birational
over $A_1$, and is normal.
Therefore $\widetilde A$ is the normalization
of $A_1$.

\bigskip
By the preceding local description, we obtain
a finite \'etale cover
$p\colon\widetilde C\to C$ of degree $m$, where
\[
\widetilde C
:=\mathcal Y\times_{\operatorname{Spec}R_1}
\operatorname{Spec}\mathbb C
\]
is the scheme-theoretic special fibre of $\mathcal Y$.
Since $C$ is smooth and $p$ is \'etale,
$\widetilde C$ is smooth.

The generic fibre of $\mathcal T_1$ is
\[
X_{K_1}:=X\times_K\operatorname{Spec}K_1.
\]
Since $X$ is smooth and geometrically connected,
$X_{K_1}$ is smooth and geometrically integral.
In particular, it is normal.
Thus normalization does not change the generic fibre,
and we obtain
\[
\mathcal Y_{K_1}\simeq X_{K_1}.
\]
Therefore $\mathcal Y_{K_1}$ is smooth.

Let $q\colon\mathcal Y\to\operatorname{Spec}R_1$
be the induced morphism. Since $h$ is flat, $\mathcal T_1$ is flat over $R_1$
by base change. Since its generic fibre $X_{K_1}$
is integral, $\mathcal T_1$ is integral.
Hence its normalization $\mathcal Y$ is also integral.
Since $q$ is dominant, the local rings of $\mathcal Y$
are torsion-free as $R_1$-modules.
As $R_1$ is a discrete valuation ring, these local
rings are flat over $R_1$. Hence $q$ is flat. Moreover, the morphism
$\mathcal T_1\to\operatorname{Spec}R_1$
is projective, and the normalization morphism
$\nu$ is finite by the preceding local description.
Consequently, $q$ is projective.

Since $q$ is flat and projective and both its generic
fibre $\mathcal Y_{K_1}$ and its special fibre
$\widetilde C$ are geometrically regular,
$q$ is a smooth projective morphism.

\bigskip
We next show that $\widetilde C$ is connected.
Since the generic fibre $X_{K_1}$ is smooth,
projective and geometrically connected, we have
$
H^0(X_{K_1},\mathcal O_{X_{K_1}})=K_1.
$
Put $M:=H^0(\mathcal Y,\mathcal O_{\mathcal Y})$.
By the properness of $q$, $M$ is a finite $R_1$-algebra.
Since $\mathcal Y$ is flat over $R_1$, restriction
to the generic fibre gives an injection
\[
M\hookrightarrow M\otimes_{R_1}K_1\simeq H^0(\mathcal Y_{K_1},
\mathcal O_{\mathcal Y_{K_1}})\simeq H^0(X_{K_1},\mathcal O_{X_{K_1}})=K_1.
\]
Consequently,
\[
R_1\subseteq M\subseteq K_1.
\]
Since $M$ is finite over $R_1$, every element of $M$
is integral over $R_1$. As $R_1$ is a discrete
valuation ring, it is integrally closed in its
fraction field $K_1$. Hence $M=R_1$.
By Stein factorization, $q$ has connected fibres.
In particular, $\widetilde C$ is connected.

We have therefore constructed a smooth
projective family with geometrically
connected fibres
$
q:\mathcal Y\longrightarrow\operatorname{Spec}R_1
$
whose generic and special fibres are
$
\mathcal Y_{K_1}\simeq X_{K_1}
$
and 
$
\mathcal Y_{\mathbb C}\simeq\widetilde C,
$
respectively.

\bigskip
Let
$
\mathcal J
:=\operatorname{Pic}^0_{\mathcal Y/R_1}
$
be the relative Jacobian of $q$. Put
$
\mathcal J_{K_1}
:=\mathcal J\times_{\operatorname{Spec}R_1}
\operatorname{Spec}K_1,~
\mathcal J_{\mathbb C}
:=\mathcal J\times_{\operatorname{Spec}R_1}
\operatorname{Spec}\mathbb C,
$
and
$
(J_X)_{K_1}
:=J_X\times_{\operatorname{Spec}K}
\operatorname{Spec}K_1.
$
By \cite[Theorem~8.1 and the discussion
following it]{MWMilneJV}, $\mathcal J$ is
an abelian scheme over $R_1$ satisfying
\begin{equation}\label{JKJC}
\mathcal J_{K_1}
\simeq
\operatorname{Pic}^0_{X_{K_1}/K_1}
\simeq (J_X)_{K_1},~
\mathcal J_{\mathbb C}
\simeq
\operatorname{Pic}^0_{\widetilde C/\mathbb C}
=J(\widetilde C).
\end{equation}

Consider the multiplication-by-two morphism
$
[2]:\mathcal J\longrightarrow\mathcal J
$
and its kernel
$
\mathcal J[2]:=\ker[2].
$
Since all residue fields of $\operatorname{Spec}R_1$
have characteristic zero, $\mathcal J[2]$ is a finite
\'etale group scheme over $R_1$
by \cite[Proposition~20.7]{MWMilneAV}.

We first establish that the restriction map
\begin{equation}\label{JRJK}
\mathcal J[2](R_1)
\longrightarrow J_X(K_1)[2]
\end{equation}
is an isomorphism. Indeed, let $P\in J_X(K_1)[2]$.
Via the identification
$\mathcal J_{K_1}\simeq(J_X)_{K_1}$ of \eqref{JKJC},
we regard $P$ as an $R_1$-morphism
$
P\colon\operatorname{Spec}K_1\longrightarrow\mathcal J.
$
Since $\mathcal J$ is proper over $R_1$,
the valuative criterion of properness gives
a unique section
$
\widetilde P\colon\operatorname{Spec}R_1
\longrightarrow\mathcal J
$
whose restriction to the generic point is $P$.
Let
$
e:\operatorname{Spec}R_1\longrightarrow\mathcal J
$
be the zero section.
Since $[2]P=0$, we have
\[
([2]\circ\widetilde P)|_{\operatorname{Spec}K_1}
=e|_{\operatorname{Spec}K_1}.
\]
By separatedness,
$
[2]\circ\widetilde P=e.
$
Thus $\widetilde P$ factors through
$\mathcal J[2]$, and we obtain
$
\mathcal J[2](R_1)\simeq J_X(K_1)[2].
$

Moreover, $R_1=\mathbb C[[u]]$ is a complete
local ring with algebraically closed
residue field $\mathbb C$.
Hence $R_1$ is strictly henselian.
Since $\mathcal J[2]$ is finite \'etale over
$R_1$, reduction modulo $(u)$ induces
an isomorphism
\begin{equation}\label{JRJC}
\mathcal J[2](R_1)
\xrightarrow{\sim}
\mathcal J[2]_{\mathbb C}(\mathbb C)
\end{equation}
\cite[Proposition~18.5.15]{EGAIV4}.
By \eqref{JKJC}, \eqref{JRJK} and \eqref{JRJC}
we obtain an isomorphism
\[
\operatorname{sp}:
J_X(K_1)[2]
\xrightarrow{\sim}
J(\widetilde C)(\mathbb C)[2].
\]

The field extension $K\hookrightarrow K_1$
induces an injective homomorphism
$
J_X(K)[2]\hookrightarrow J_X(K_1)[2].
$
Composing it with the isomorphism
$\operatorname{sp}$, we obtain an injective homomorphism
\[
J_X(K)[2]\hookrightarrow J(\widetilde C)(\mathbb C)[2].
\]

\bigskip
Let $\zeta\in\mathbb C$ be a primitive
$m$th root of unity, and let
$
\sigma:R_1\longrightarrow R_1,~ u\longmapsto\zeta u
$
be the corresponding generator of the cyclic Galois group.
Since
$
\sigma(t_b)=\sigma(u^m)
=(\zeta u)^m=u^m=t_b,
$
the automorphism $\sigma$ fixes $R_0$
and $K_0$ pointwise.
In particular, it fixes $K$ pointwise.

The automorphism of $\mathcal T_1$
induced by $\sigma$ lifts to its normalization
$\mathcal Y$.
Locally, this lift is given by
\[
z\longmapsto z,
\qquad
v=\frac{u}{z}\longmapsto\zeta v.
\]
Restricting to the special fibre gives
an automorphism
$
\tau:\widetilde C\longrightarrow\widetilde C.
$
Since $\zeta$ is a primitive $m$th root of unity
and $v$ is invertible, the action of $\langle\tau\rangle$
on every geometric fibre of $p$ is simply transitive.
Consequently,\[
\operatorname{ord}(\tau)=m,
\qquad
C\simeq\widetilde C/\langle\tau\rangle,
\]
and $p$ is a cyclic \'etale cover.

Put
\[
G:=\langle\tau\rangle\simeq\mathbb Z/m\mathbb Z.
\]
The action on $\mathcal Y$ induces, by
functoriality of the relative Jacobian,
an action on $\mathcal J$ compatible with
the action on $\operatorname{Spec}R_1$.
On the special fibre, the induced action
on $J(\widetilde C)$ is given by pullback
under $\tau$.

Let $P\in J_X(K)[2]$, and denote its image
in $J_X(K_1)[2]$ by $P_{K_1}$.
Since $\sigma$ fixes $K$ pointwise, we have
\[
\sigma^*P_{K_1}=P_{K_1}.
\]
By uniqueness of extension to a section
of $\mathcal J[2]$ over $R_1$, the extension
of $P_{K_1}$ is invariant under the induced
action.

Since specialization is compatible with
this action, we obtain
$
\tau^*\operatorname{sp}(P_{K_1})
=\operatorname{sp}(\sigma^*P_{K_1})=\operatorname{sp}(P_{K_1}).
$
Therefore
$
\operatorname{sp}(P_{K_1})
\in J(\widetilde C)(\mathbb C)[2]^G,
$
where
$
J(\widetilde C)(\mathbb C)[2]^G
:=\{Q\in J(\widetilde C)(\mathbb C)[2]~|~
\tau^*Q=Q\}.
$
It follows that specialization induces
an injective homomorphism
\[
J_X(K)[2]
\hookrightarrow J(\widetilde C)(\mathbb C)[2]^G.
\]

\bigskip
For the quotient morphism $p\colon\widetilde C\to C$ by $G$,
the pullback $p^*\colon J(C)\to J(\widetilde C)$ and norm homomorphisms $\operatorname{Nm}_p\colon J(\widetilde C)\to J(C)$
satisfy
\[
\operatorname{Nm}_p\circ p^*=[m]
\quad\text{on }J(C),
\qquad
p^*\circ\operatorname{Nm}_p
=\sum_{i=0}^{m-1}(\tau^i)^*
\quad\text{on }J(\widetilde C).
\]
The equality $p\circ\tau=p$ implies
$
\tau^*\circ p^*
=(p\circ\tau)^*=p^*.
$
Thus pullback restricts to a homomorphism
\[
p^*:J(C)(\mathbb C)[2]
\longrightarrow J(\widetilde C)(\mathbb C)[2]^G.
\]
Likewise, the norm restricts to a homomorphism
\[
\operatorname{Nm}_p:
J(\widetilde C)(\mathbb C)[2]^G
\longrightarrow J(C)(\mathbb C)[2].
\]

As $m$ is odd, we may write $m=2l+1$
for some integer $l\geq 0$.
For every $P\in J(C)(\mathbb C)[2]$,
we therefore have
$
\operatorname{Nm}_p(p^*P)=[m]P=(2l+1)P=l(2P)+P=P.
$
Hence
\[
\operatorname{Nm}_p\circ p^*
=\operatorname{id}
\quad\text{on }J(C)(\mathbb C)[2].
\]
On the other hand, let
$
Q\in J(\widetilde C)(\mathbb C)[2]^G.
$
Since $Q$ is $G$-invariant,
$(\tau^i)^*Q=Q$ for every $i=0,\ldots,m-1.$
Consequently,
$
p^*(\operatorname{Nm}_p(Q))=\sum_{i=0}^{m-1}(\tau^i)^*Q=mQ=(2l+1)Q=l(2Q)+Q=Q.
$
Thus
\[
p^*\circ\operatorname{Nm}_p
=\operatorname{id}
\quad\text{on }J(\widetilde C)(\mathbb C)[2]^G.
\]
It follows that $p^*$ and $\operatorname{Nm}_p$
are mutually inverse isomorphisms
\[
J(C)(\mathbb C)[2]
\overset{p^*}{\underset{\operatorname{Nm}_p}{\rightleftarrows}}
J(\widetilde C)(\mathbb C)[2]^G.
\] Combining this isomorphism with the
injective specialization homomorphism,
we obtain
\[
J_X(K)[2]
\hookrightarrow
J(\widetilde C)(\mathbb C)[2]^G
\xrightarrow[\simeq]{\operatorname{Nm}_p}
J(C)(\mathbb C)[2].
\]

Finally, since $J(C)$ is an abelian variety
of dimension $g(C)$ over $\mathbb C$, we have
$
J(C)(\mathbb C)[2]
\simeq(\mathbb Z/2\mathbb Z)^{2g(C)}.
$
Therefore
\[
\#J_X(K)[2]
\leq\#J(C)(\mathbb C)[2]
=2^{2g(C)}.
\]
This completes the proof.
\end{proof}
\subsubsection*{The vertical lattice in configuration (i)}

In configuration \textup{(i)}, Lemma~\ref{lem:pencil} gives a fibration
$\varphi:W\to\PP^1_{\CC}$ with fibre class $H=3\Gamma_1$.
Its unique multiple fibre is $3\Gamma_1$, and it has the reducible fibre
\[
 H_0=\Gamma_0+N_0+2Z+N_1+N_2 .
\]

\begin{lem}\label{lem:mw-vertical}
The subgroup $V_\varphi$ of $\Pic(W)$ is generated by
$\Gamma_1,N_0,\ldots,N_{10}$ and $Z$.
\end{lem}
\begin{proof}
Set $L:=\Gamma_1^\perp/\mathbb Z\Gamma_1$, where the orthogonal
complement is taken in $\Pic(W)$. The intersection matrix of
$\Gamma_1$ and $G$ is
$\left(\begin{smallmatrix}0&1\\1&-1\end{smallmatrix}\right)$.
Thus $M=\langle\Gamma_1,G\rangle_{\mathbb Z}$ is a
unimodular sublattice of $\operatorname{Pic}(W)$
of signature $(1,1)$. Hence
\[
\operatorname{Pic}(W)=M\oplus M^\perp.
\]
For any $D\in\Gamma_1^\perp$, write
\[
D=a\Gamma_1+bG+D_0,
\qquad a,b\in\mathbb Z,\quad D_0\in M^\perp.
\]
Then
$
0=D\cdot\Gamma_1
=a\Gamma_1^2+bG\cdot\Gamma_1+D_0\cdot\Gamma_1
=b.
$
Hence
\[
\Gamma_1^\perp=\mathbb Z\Gamma_1\oplus M^\perp.
\]
Thus the natural homomorphism
\[
M^\perp\longrightarrow
\Gamma_1^\perp/\mathbb Z\Gamma_1=L
\]
is an isomorphism preserving the intersection form.
Therefore $M^\perp$ is isometric to $L$.
Since $W$ is rational and $\rho(W)=14$, the intersection form on
$\Pic(W)$ is unimodular of signature $(1,13)$. Hence $L$ is negative
definite and unimodular of rank $12$.

Let $r_v$ be the number of irreducible components of the fibre over $v$.
By Zariski's lemma \cite[Corollary~VIII.4]{Beauville}, their classes span
a negative definite subspace of dimension $r_v-1$ in $L\otimes\mathbb Q$.
Distinct fibres are disjoint, so $\sum_v(r_v-1)\le 12$.

The fibre $H_0$ contributes $4$ to this sum. The eight nodal curves
$N_3,\ldots,N_{10}$ lie in fibres other than $H_0$. A fibre containing
$k$ of them has at least one further component, since any nonzero
divisor supported on these disjoint $(-2)$-curves has negative square.
Such a fibre contributes at least $k$. Hence
\[
 4+8\le\sum_v(r_v-1)\le\operatorname{rank}L=12 .
\]
Equality shows that each of these fibres has exactly one further
component and that all remaining fibres are irreducible.

Each such fibre has the form
\[
 E=aC+\sum_{i\in I}b_iN_i,\qquad \varnothing\ne I\subseteq\{3,\ldots,10\}.
\] Intersecting $E$ with $G$
and with $N_i$, respectively, gives
\[
 a(G\cdot C)=3,\qquad a(C\cdot N_i)=2b_i\quad(i\in I).
\]
Thus $a=1$ or $3$. If $a=3$, then $3$ divides every $b_i$ and $E$
is a multiple fibre, contrary to the uniqueness of $3\Gamma_1$.
Hence $a=1$ and $C\equiv3\Gamma_1-\sum_{i\in I}b_iN_i$.
In $H_0$ we have $\Gamma_0\equiv3\Gamma_1-N_0-2Z-N_1-N_2$.
Each irreducible fibre has reduced support of class $3\Gamma_1$ or
$\Gamma_1$, the latter occurring for the triple fibre. This gives
the asserted generators of $V_\varphi$.
\end{proof}

\begin{prop}\label{prop:mw-i}
Configuration \textup{(i)} does not occur.
\end{prop}
\begin{proof}
Let $X/K$ be the generic fibre of $\varphi$. Put
$L=\Gamma_1^\perp/\mathbb Z\Gamma_1$ and let $R$ be the image
of $V_\varphi$ in $L$. By Lemma~\ref{lem:mw-vertical}, $R$ is
generated by $Z,N_0,\ldots,N_{10}$. The curve $Z$ meets each of
$N_0,N_1,N_2$ once and is disjoint from $N_3,\ldots,N_{10}$.
Since the $N_i$ are pairwise disjoint, the intersection matrix gives
\[
 R\simeq D_4(-1)\oplus A_1(-1)^{\oplus 8},\qquad
 |\det R|=4\cdot 2^8=2^{10}.
\]
Thus $R$ has full rank in $L$. By unimodularity of $L$,
\[
 [L:R]^2=\frac{|\det R|}{|\det L|}=2^{10},\qquad |L/R|=32 .
\]

Let $R^\vee$ denote the dual lattice of $R$.
The discriminant groups of $D_4$ and $A_1$ are
$(\mathbb Z/2)^2$ and $\mathbb Z/2$, respectively.
Hence $2(R^\vee/R)=0$.
Since $R\subseteq L=L^\vee\subseteq R^\vee$,
we have $2(L/R)=0$.
Together with $|L/R|=32$, this yields
\[
L/R\cong(\mathbb Z/2)^5.
\]

Now $H=3\Gamma_1$ and $\Gamma_1\in V_\varphi$. Thus
$H^\perp/V_\varphi\cong L/R$, and Lemma~\ref{lem:mw-restrict} gives
an injection $(\mathbb Z/2)^5\hookrightarrow J_X(K)[2]$.
On the other hand, applying Lemma~\ref{lem:mw-special} to the triple
fibre $3\Gamma_1$ gives
\[
 \#J_X(K)[2]\le 2^{2g(\Gamma_1)}=16,
\]
a contradiction.
\end{proof}

\appendix
\refstepcounter{section}\label{app:curves}
\section*{Appendix.  }

\subsection{Genus two curves}

\begin{lem}\label{lem:genus2degree4}
Let $C$ be a smooth complex curve of genus two, and let
$\gamma:C\to\PP^1$ be a morphism of degree four. Suppose that
$\gamma^*(t_j)$ is even for four distinct values $t_1,\ldots,t_4$.
Let $\beta:E\to\PP^1$ be the elliptic double cover branched at these
four values.

Then $\gamma$ factors through the hyperelliptic morphism of $C$
or through $\beta$. Moreover,
\begin{itemize}
\item If $\gamma$ factors through the hyperelliptic morphism, then $\gamma^*\mO_{\PP^1}(1)\cong\omega_C^{\otimes 2}$.
\item If $\gamma$ factors through $\beta$, then, writing
$\delta_j=\tfrac12\gamma^*(t_j)$, one has
\[
 \mO_C(\delta_1+\cdots+\delta_4)
 \cong \gamma^*\mO_{\PP^1}(2).
\]
\end{itemize}
\end{lem}

\begin{proof}
Set $\delta=\gamma^*\mO_{\PP^1}(1)$. 
By Riemann--Roch, $h^0(C,\delta)=3$.
The linear system $|\delta|$ is base point free, since it contains
the pencil defining $\gamma$. The linear system $|\delta|$ induces a
morphism $\varphi_{|\delta|}\colon C\rightarrow\PP^2$.
The morphism $\gamma$ is obtained by projection from a
point $p_0$ outside its image. If the image is a conic, the map to the
conic is the hyperelliptic morphism.

Otherwise the map is birational onto an integral plane quartic $Q$.

Take coordinates $[X:Y:Z]$ such that $p_0=[0:0:1]$.
Since $p_0\notin Q$, we may take the equation of $Q$ to be monic in $Z$.
A linear change of $Z$ removes the cubic term, giving
\[
 Z^4+a_2(X,Y)Z^2+a_3(X,Y)Z+a_4(X,Y)=0,
\]
where $a_i(X,Y)$ is a homogeneous polynomial of degree $i$, $i=2,3,4$.

Write $t_j=[x_j:y_j]$ for $j=1,\ldots,4$.
The intersection multiplicity of the corresponding line with $Q$
is the sum of its vanishing orders on the branches of the normalization $C$.
Since $\gamma^*(t_j)$ is even, the polynomial
\[
 Z^4+a_2(x_j,y_j)Z^2+a_3(x_j,y_j)Z+a_4(x_j,y_j)
\]
is a square. Its cubic coefficient is zero, so it has the form
$(Z^2+d_j)^2$ with $d_j\in\CC$.
It follows that $a_3(x_j,y_j)=0$ and
$a_2(x_j,y_j)^2-4a_4(x_j,y_j)=0$ for $j=1,\ldots,4$.

As $a_3(X,Y)$ has degree three and vanishes at four distinct points,
$a_3(X,Y)=0$. The quartic $a_2(X,Y)^2-4a_4(X,Y)$ vanishes at the same four points
and is not identically zero, since $Q$ is integral. Thus its four
zeros are simple, so we may take
\[
 E=\{U^2=a_2(X,Y)^2-4a_4(X,Y)\}\subset\PP(1,1,2),
 \qquad \beta([X:Y:U])=[X:Y].
\]
On $Q$ one has $(2Z^2+a_2(X,Y))^2=a_2(X,Y)^2-4a_4(X,Y)$, so the map
$h:C\to E$ given by
\[
 p\mapsto [X:Y:2Z^2+a_2(X,Y)]
 \qquad\text{if }\varphi_{|\delta|}(p)=[X:Y:Z]
\]
is a double cover and $\gamma$ factors through it.

Finally, if $\gamma=\beta\circ h$ and $e_j$ is the ramification point
of $\beta$ over $t_j$, then $\delta_j=h^*(e_j)$. Since $K_E\equiv0$,
the Riemann--Hurwitz formula gives
$\mO_E(e_1+\cdots+e_4)\cong\beta^*\mO_{\PP^1}(2)$.
Pulling back by $h$ proves the assertion.
\end{proof}

The following lemma is over an algebraically closed field of characteristic zero.

\begin{lem}\label{lem:vanishing}
Let $C$ be a smooth genus-two curve, $p\in C$, and
$0\ne\mathcal N\in\Pic^0(C)$ with $3\mathcal N=K_C-2p$.
Then $h^0(\mathcal N+p)=h^0(2\mathcal N+p)=0$.
\end{lem}
\begin{proof}
Suppose first that $h^0(\mathcal N+p)>0$. Then
$\mathcal N+p\equiv r$ for some $r\in C$, and
$3r\equiv3\mathcal N+3p\equiv K_C+p$. By Riemann--Roch,
$h^0(K_C+p)=2=h^0(K_C)$. Thus $p$ is a fixed point of $|K_C+p|$.
Since $3r$ belongs to this system, $r=p$, contrary to $\mathcal N\ne0$.

Suppose now that $2\mathcal N+p\equiv r$ for some $r\in C$. Then
$3r+p\equiv6\mathcal N+4p\equiv2K_C$. Let $h:C\to\PP^1$
be the hyperelliptic map. Since $\omega_C\cong h^*\cO_{\PP^1}(1)$ and
$h^0(2K_C)=3$, every member of $|2K_C|$ is pulled back from $\PP^1$.
If $r$ is unramified, its conjugate must occur in $3r+p$ with the
same multiplicity as $r$. The conjugate occurs at most once, whereas
$r$ occurs at least three times. Hence $r$ is a Weierstrass point.
Its multiplicity in a pullback is even, so $p=r$. Now
$2\mathcal N=r-p=0$ and $3\mathcal N=K_C-2p=0$, again a contradiction.
\end{proof}

\subsection{Genus three curves}

Let $\gamma\colon C\to\mathbb P^1$ be a finite morphism
of degree $d$, and let $t_1,\ldots,t_s$ be its distinct
branch values. For each $i$, write
\[
\gamma^*(t_i)=\sum_{j=1}^{r_i}e_{ij}p_{ij},
\qquad
\sum_{j=1}^{r_i}e_{ij}=d,
\]
where the $p_{ij}$ are distinct points and $e_{ij}$
is the ramification index at $p_{ij}$.
The branch profile of $\gamma$ is the collection
of partitions
\[
(e_{11},\ldots,e_{1r_1})\cdots
(e_{s1},\ldots,e_{sr_s}),
\]
considered up to permutation of the partitions
and of the entries within each partition.
A partition occurring $k$ times is denoted
by that partition with superscript $k$.

\begin{lem}\label{lem:genusthree}
Let $C$ be a smooth connected projective genus-three curve over an
algebraically closed field of characteristic zero. Suppose
$\gamma:C\to\PP^1$ has degree six and branch profile
$(2,2,2)^5(2,1,1,1,1)$ or $(2,2,2)^4(4,2)$.
Then $C$ is hyperelliptic and $\gamma$ factors through its hyperelliptic
double cover. Every effective odd theta characteristic on $C$ is
represented by two distinct Weierstrass points. 
\end{lem}
\begin{proof}
We first reduce the hyperellipticity and factorization assertions to the case over $\mathbb C$.
Let $k$ be the algebraically closed ground field of characteristic
zero. Since $C$ and $\gamma$ are of finite presentation, there is a
subfield $k_0\subseteq k$, finitely generated over $\mathbb Q$,
and a morphism
\[
\gamma_0\colon C_0\longrightarrow\mathbb P^1_{k_0}
\]
whose base change to $k$ is $\gamma$. We may take $C_0$ to be
smooth, projective and geometrically connected, and $\gamma_0$
to be finite of degree six. Let $\overline{k_0}$ be an algebraic
closure of $k_0$ contained in $k$. An embedding
$k_0\hookrightarrow\mathbb C$ extends to an embedding
$\overline{k_0}\hookrightarrow\mathbb C$. For $F=k,\overline{k_0}$ or $\mathbb C$, write
\[
C_F:=C_0\times_{k_0}\operatorname{Spec}F,
\qquad
\gamma_F:=\gamma_0\times_{k_0}\operatorname{Spec}F.
\]
The two base changes have the same genus, degree and branch
profile, since ramification indices are preserved under
extensions of algebraically closed fields.

For a smooth projective genus-three curve $Y$ over an
algebraically closed field $F$, let
\[
W^1_2(Y)(F):=\{[\mathcal L]\in\operatorname{Pic}^2_{Y/F}(F):
 h^0(Y,\mathcal L)\geq 2\}
\]
be the set of $F$-points of the Brill--Noether locus
$W^1_2(Y)$. We have
\[
Y\text{ is hyperelliptic}
\textrm{ iff } W^1_2(Y)\neq\varnothing.
\]
The formation of $W^1_2(Y)$ commutes with extension of the ground field.
Its nonemptiness is therefore unchanged by extension of
algebraically closed fields. In particular,
\[
W^1_2(C_k)\neq\varnothing
\Longleftrightarrow
W^1_2(C_{\overline{k_0}})\neq\varnothing
\Longleftrightarrow W^1_2(C_{\mathbb C})\neq\varnothing.
\]

If $C_{\mathbb C}$ is hyperelliptic, so is
$C_{\overline{k_0}}$, and its hyperelliptic involution
$\iota_{\overline{k_0}}$ is unique. Its base changes to
$k$ and $\mathbb C$ are consequently the hyperelliptic
involutions of $C_k$ and $C_{\mathbb C}$, respectively.
If
\[
\gamma_{\mathbb C}\circ\iota_{\mathbb C}
=\gamma_{\mathbb C},
\]
then, by faithful flatness of the field extension
$\overline{k_0}\subseteq\mathbb C$, we obtain
\[
\gamma_{\overline{k_0}}\circ\iota_{\overline{k_0}}
=\gamma_{\overline{k_0}}.
\]
Base change to $k$ gives
$\gamma\circ\iota_k=\gamma$. This equality implies that
$\gamma$ factors through the quotient by $\iota_k$, which
is the hyperelliptic double cover of $C$.
It therefore suffices to prove hyperellipticity and the
factorization over $\mathbb C$. Until the final part of the
proof, we assume that $k=\mathbb C$.

We analyze the branch cycles of $\gamma$ using an outer automorphism of $S_6$.
Let $B\subset\mathbb P^1_{\mathbb C}$ be the branch locus
of $\gamma$, and put $U:=\mathbb P^1_{\mathbb C}\setminus B$.
Choose a base point $t_*\in U$ and label the six points of
$\gamma^{-1}(t_*)$ by $1,\ldots,6$. The restriction
\[
\gamma^{-1}(U)\longrightarrow U
\]
is a connected unramified topological covering of degree six.
The associated monodromy homomorphism
\[
\mu\colon\pi_1(U,t_*)\longrightarrow S_6
\]
has transitive image $G:=\operatorname{Im}(\mu)$. In particular,
\[
6\mid |G|.
\]
For each branch value, choose a positively oriented branch loop.
We choose the loops and their ordering so that their product is
one and the exceptional branch value is last. Let
$\sigma_1,\ldots,\sigma_{r+1}\in S_6$ be the images of these
loops under $\mu$. Their cycle types are the ramification
partitions over the corresponding branch values. Thus
\[
G=\langle\sigma_1,\ldots,\sigma_{r+1}\rangle,
\qquad \sigma_1\cdots\sigma_{r+1}=1,
\]
where the two cases are given by
\[
\begin{array}{c|c|c|c}
 &r&\text{type of }\sigma_i\ (1\leq i\leq r)
 &\text{type of }\sigma_{r+1}\\ \hline
\text{(I)}&5&(2,2,2)&(2,1,1,1,1)\\
\text{(II)}&4&(2,2,2)&(4,2).
\end{array}
\]

Let $\omega\colon S_6\xrightarrow{\sim}S_6$ be an
outer automorphism interchanging the conjugacy
classes of transpositions and triple transpositions,
as in \cite[Section~1]{HMSV}.
As transpositions generate $S_6$ and triple
transpositions are odd, $\omega$ preserves parity.
Moreover, $\omega$ preserves the order of each element.
Since $(4,2)$ is the only cycle type of even
permutations of order four in $S_6$, its conjugacy
class is preserved by $\omega$.

Set
\[
s_i:=\omega(\sigma_i)\quad(1\leq i\leq r),
\qquad w:=s_1\cdots s_r,
\qquad G':=\omega(G).
\]
Then every $s_i$ is a transposition and
\[
\omega(\sigma_{r+1})=w^{-1}.
\]
Consequently,
\[
G'=\langle s_1,\ldots,s_r\rangle,
\qquad
\begin{cases}
w\text{ has type }(2,2,2)&\text{in case (I)},\\
w\text{ has type }(4,2)&\text{in case (II)}.
\end{cases}
\]
The latter assertion follows because a permutation and its
inverse have the same cycle type.

To study these transpositions, let $\mathcal G$ be the graph on the vertex set
$\{1,\ldots,6\}$ with one edge for each transposition $s_i$,
joining the two letters exchanged by $s_i$. Repeated edges
are allowed. Each connected component is preserved by every
$s_i$ and hence by $w$.

We first record an elementary bound. Suppose that a product
of $r$ transpositions on $n$ letters has $c$ cycles, including
fixed points, and that 
\[
\textrm{the associated graph is connected.}
\]
Starting with the identity permutation, multiply successively
by the $r$ transpositions. Each multiplication either joins
two cycles into one or splits a cycle into two. Let $j$ and
$\ell$ be the numbers of these two operations, respectively.
Since the identity has $n$ cycles, we have
\[
r=j+\ell,\qquad c=n-j+\ell.
\]
At each step at which the new edge joins two previously
distinct graph components, the letters at its ends belong
to different cycles of the preceding product. Such a step
is therefore a joining operation. A connected graph on $n$
vertices requires exactly $n-1$ such mergers of components.
It follows that $j\geq n-1$, and hence
\[
r=2j-n+c\geq n+c-2.
\]

In case (I), we have $n=6$, $r=5$ and $c=3$.
If $\mathcal G$ were connected, the preceding inequality
would give
\[
5\geq 6+3-2=7,
\]
a contradiction. Since every connected component of
$\mathcal G$ is a union of cycles of $w$, and $w$ is a
product of three disjoint transpositions, the possible
component sizes are $4+2$ or $2+2+2$. In the latter case,
\[
G'\subseteq S_2\times S_2\times S_2,
\]
so that $|G'|$ divides $8$. This is impossible because
$|G'|=|G|$ and $6\mid |G|$. Thus the component sizes in
case (I) are $4+2$.

In case (II), we have $n=6$, $r=4$ and $c=2$.
Connectedness would imply
\[
4\geq 6+2-2=6,
\]
again a contradiction. The two cycles of $w$ have lengths
four and two. Since each graph component is a union of
these cycles, the only possible component sizes are $4+2$.

We now use the two components of $\mathcal G$ to construct an invariant block system for $G$.
Let $V_4$ and $V_2$ be the vertex sets of the two
connected components of $\mathcal G$, with
$|V_4|=4$ and $|V_2|=2$.
Let $s\in S_6$ be the transposition interchanging
the two elements of $V_2$.

Every generator $s_i$ of $G'$ is either equal to $s$
or has support contained in $V_4$.
Thus $s_is=ss_i$ for every $i=1,\ldots,r$, and hence
\[
G'=\langle s_1,\ldots,s_r\rangle
\subseteq C_{S_6}(s),
\]
where $C_{S_6}(s)$ denotes the centralizer of $s$
in $S_6$.

Set $\kappa:=\omega^{-1}(s)$.
Applying $\omega^{-1}$ to the above inclusion gives
\[
G=\omega^{-1}(G')
\subseteq\omega^{-1}(C_{S_6}(s))
=C_{S_6}(\kappa).
\]
As $\omega$ interchanges transpositions and triple
transpositions, $\kappa$ is a triple transposition.
After relabelling the six letters, we may assume that
$
\kappa=(1\,2)(3\,4)(5\,6).
$
For any $g\in G$, we have $g\kappa=\kappa g$.
Thus, for every $x\in\{1,\ldots,6\}$,
\[
g(\{x,\kappa(x)\})=\{g(x),g(\kappa(x))\}=\{g(x),\kappa(g(x))\}.
\]
Consequently, $G$ preserves the partition
$
\mathcal B
:=\bigl\{\{1,2\},\{3,4\},\{5,6\}\bigr\}.
$

Put $\Delta:=\{1,2\}$ and define the stabilizers
\[
G_1:=\{g\in G:g(1)=1\},\qquad
G_\Delta:=\{g\in G:g(\Delta)=\Delta\}.
\]
Then $G_1\subseteq G_\Delta\subseteq G$.
Since $G$ acts transitively on the six letters and therefore
on the three blocks, the orbit--stabilizer theorem gives
\[
[G:G_1]=6,\qquad [G:G_\Delta]=3,
\qquad [G_\Delta:G_1]=2.
\]

Let $F:=\mathbb C(\mathbb P^1)$ be the function field
of $\mathbb P^1$, and denote by $\mathbb C(C)$ the
function field of $C$. The morphism $\gamma$ induces
a field extension $F\hookrightarrow\mathbb C(C)$
of degree six. Let $M/F$ be a Galois closure of
this extension.
By the monodromy description of the Galois closure,
we identify $\operatorname{Gal}(M/F)$ with $G$,
with the natural inclusion $\mathbb C(C)\hookrightarrow M$
corresponding to the label $1$.
Under this identification,
\[
G_1=\operatorname{Gal}(M/\mathbb C(C)).
\]
By Galois correspondence, the above subgroup
inclusions give the field inclusions
\[
F=M^G\subseteq M^{G_\Delta}
\subseteq M^{G_1}=\mathbb C(C)
\]
with
$
[M^{G_\Delta}:F]=3$ and $[\mathbb C(C):M^{G_\Delta}]=2.
$
Let $D$ be the smooth connected projective curve
with function field $M^{G_\Delta}$, obtained by
normalizing $\mathbb P^1$ in this field.
The inclusions of function fields induce morphisms
\[
C\xrightarrow{h}D\xrightarrow{\beta}\mathbb P^1
\]
satisfying
$
\gamma=\beta\circ h,~\deg h=2$ and $\deg\beta=3.$

We determine the genus of $D$ from the ramification of $h$ and $\beta$.
Write $d:=g(D)$ and let $R_h$ and $R_\beta$ be the
ramification divisors of $h$ and $\beta$, respectively.
Let $B_h\subset D$ denote the branch locus of $h$.
The Riemann--Hurwitz formula gives
$
2d-2=3(-2)+\deg R_\beta
$ 
and 
$
2\cdot3-2=2(2d-2)+\deg R_h.
$
Consequently,
\[
\deg R_\beta=2d+4,~\deg R_h=8-4d.
\]

For $t\in\mathbb P^1$, write
$\beta^*(t)=\sum_j a_jq_j$ with $\sum_j a_j=3$.
Then
\[
\gamma^*(t)=h^*\beta^*(t)=\sum_j a_j h^*(q_j).
\]
For each $q_j$, the degree-two morphism $h$ has one of
exactly two fibre types:
\[
h^*(q_j)=
\begin{cases}
x_j+x'_j & \textrm{ for } q_j\notin B_h \textrm{ such that } x_j\neq x'_j,\\
2x_j & \textrm{ for } q_j\in B_h.
\end{cases}
\]
Thus a point of multiplicity $a_j$ in $\beta^*(t)$
contributes either two entries $(a_j,a_j)$ or one entry
$2a_j$ to the partition of $\gamma^*(t)$, according as
$q_j\notin B_h$ or $q_j\in B_h$.

The possible partitions of three for $\beta^*(t)$ are
$(1,1,1)$, $(2,1)$ and $(3)$. The last type cannot occur:
a fibre $3q$ would give either $(3,3)$ or $(6)$ for
$\gamma^*(t)$, neither of which occurs in the prescribed
branch profiles. The unramified fibres of $\gamma$ cannot
contain any ramification of $h$ or $\beta$, since for
$x\in C$ we have
\[
e_x(\gamma)=e_x(h)e_{h(x)}(\beta).
\]

We now enumerate the possibilities over a branch value of
$\gamma$.
If $\beta^*(t)=q_1+q_2+q_3$ and exactly $b$ of these
three points lie in $B_h$, then $\gamma^*(t)$ has $b$
entries equal to two and $6-2b$ entries equal to one.
If $\beta^*(t)=2q+r$ with $q\neq r$, the four
possibilities are
\[
\begin{array}{c|c}
B_h\cap\{q,r\}&\text{type of }\gamma^*(t)\\ \hline
\varnothing&(2,2,1,1)\\
\{r\}&(2,2,2)\\
\{q\}&(4,1,1)\\
\{q,r\}&(4,2).
\end{array}
\]
Consequently, for the prescribed profiles, the complete list
of possibilities over branch values is
\[
\begin{array}{c|c|c|c|c}
\text{type of }\gamma^*(t)&\beta^*(t)&
 B_h\cap\operatorname{Supp}(\beta^*(t))&
 R_\beta&R_h\\ \hline
(2,1,1,1,1)&q_1+q_2+q_3&\{q_1\}&0&1\\
(2,2,2)&q_1+q_2+q_3&\{q_1,q_2,q_3\}&0&3\\
(2,2,2)&2q+r&\{r\}&1&1\\
(4,2)&2q+r&\{q,r\}&1&2.
\end{array}
\]
The points in each displayed support are distinct. The
contribution to $\deg R_\beta$ is $\sum_j(a_j-1)$, and
each point in $B_h$ contributes one to $\deg R_h$.
This explains the last two columns.

In case (I), let $k_1$ be the number of the five branch
values of type $(2,2,2)$ for which $\beta^*(t)$ has type
$(2,1)$. The branch value of type $(2,1,1,1,1)$ does
not contribute to $\deg R_\beta$. Hence
\[
2d+4=\deg R_\beta=k_1\leq5.
\]
Since $d$ is a nonnegative integer, we obtain $d=0$.

In case (II), let $k_2$ be the number of the four branch
values of type $(2,2,2)$ for which $\beta^*(t)$ has type
$(2,1)$. The branch value of type $(4,2)$ contributes one
to $\deg R_\beta$. Thus
\[
2d+4=\deg R_\beta=k_2+1\leq5.
\]
It follows that $d=0$.

In both cases, $g(D)=0$. As $D$ is a smooth connected
projective curve over $\mathbb C$, we have $D\simeq\mathbb P^1$.
The morphism $h\colon C\to D\simeq\mathbb P^1$ has degree
two and is therefore the hyperelliptic morphism of $C$.
Moreover, $\gamma=\beta\circ h$ by construction. This proves
the first assertion over $\mathbb C$, and the reduction above
proves it over the original ground field $k$.

It remains to consider effective odd theta characteristics over the original algebraically
closed field $k$ of characteristic zero.
By the classification of theta characteristics on
hyperelliptic curves
\cite[Section~4, pp.~190--191]{Mumford1971},
every odd theta characteristic on a hyperelliptic
curve of genus three is represented by the sum of
two distinct Weierstrass points and has exactly
one independent global section.
\end{proof}

\section*{Acknowledgements}

The third author was supported by the National
Research Foundation of Korea (NRF) grant funded by
the Korea government (MSIT) (RS-2026-25606491).

During the preparation of this manuscript, ChatGPT
(OpenAI) was used to assist in exploring proof
strategies, reviewing and refining mathematical
arguments, identifying relevant references, and
improving the mathematical exposition.
The authors take full responsibility for the
mathematical content and correctness of the manuscript.

\bigskip
\noindent Xiang Chen, Yifan Chen and Han Zhang\\
School of Mathematical Sciences, Beihang University, 9 Nanshan Street,
Shahe Higher Education Park, Changping, Beijing, 102206, P. R. China\\
Email: \texttt{SY2509110@buaa.edu.cn} (Xiang Chen)\\
Email: \texttt{chenyifan1984@buaa.edu.cn} (Yifan Chen)\\
Email: \texttt{zh20010209@buaa.edu.cn} (Han Zhang)\\
YongJoo Shin\\
Gyeongsang National University, Jinju, 52828, Republic of Korea\\
Email: \texttt{haushin@gnu.ac.kr}
\end{document}